\documentclass[11pt]{amsart}
\usepackage{amsmath,amssymb,amsthm}
\usepackage[margin=1in]{geometry}
\usepackage[hidelinks]{hyperref}
\usepackage{xcolor}

\numberwithin{equation}{section}
\newtheorem{theorem}{Theorem}[section]
\newtheorem{proposition}[theorem]{Proposition}
\newtheorem{lemma}[theorem]{Lemma}
\newtheorem{corollary}[theorem]{Corollary}
\theoremstyle{definition}

\theoremstyle{remark}
\newtheorem{remark}[theorem]{Remark}

\newcommand{\C}{\mathbb C}
\newcommand{\Q}{\mathbb Q}
\newcommand{\PP}{\mathbb P}
\newcommand{\cO}{\mathcal O}
\newcommand{\s}{\sigma}

\newcommand{\Km}{{K_{\mathcal{X}^\circ_{B_m}/B_m}^{\otimes m}}}
\newcommand{\Qc}{{\mathcal{X}^\circ_{B_m}}}
\newcommand{\R}{\mathcal O_X(mD_h)}
\newcommand{\reg}{{U^{\mathrm{reg}}}}
\DeclareMathOperator{\Tr}{Tr}

\title[Iitaka subadditivity for log-general-type fibers]{Iitaka subadditivity for log-general-type fibers via fixed-point metrics}
\hypersetup{pdftitle={Iitaka subadditivity for log-general-type fibers via fixed-point metrics}}
\author{Jixiang Fu}
\address{Fudan University}
\email{majxfu@fudan.edu.cn}

\author{Yunyang Xiao}
\address{Fudan University}
\email{23110840015@m.fudan.edu.cn}
\date{}

\begin{document}
\begin{abstract}
Let $f:X\to Y$ be an algebraic fiber space between smooth connected projective varieties. Suppose $(X,\Delta)$ is an effective rational klt pair such that $K_F+\Delta_F$ is big on a general fiber $F$. We construct a linear subsystem of $N(K_{X/Y}+\Delta)$ for some $N>0$ so that the induced rational map is generically finite on a general fiber $F$. By constructing a birational classifying family for log pairs and descending the metric induced by the fixed-point metric, we obtain the desired linear subsystem from a big rational line bundle on a projective compactification of the classifying family. From this, we obtain an analytic proof of the Iitaka subadditivity for algebraic fiber spaces with log-general-type fibers.
\end{abstract}
\maketitle

\section{Introduction}\label{sec:introduction}

Let $f:X\to Y$ be an algebraic fiber space, that is, a surjective projective morphism with connected fibers, between smooth connected projective varieties over $\C$. Let $\Delta\geq0$ be a rational divisor such that $(X,\Delta)$ is a Kawamata log terminal (klt) pair. Assume that on a general fiber $F$ the pair $(F,\Delta_F)$ is klt and $K_{F}+\Delta_F$ is big, where $\Delta_F=\Delta|_F$. 

An assertion holds on a general fiber if it is true on $X_y$ for every $y$ in some dense Zariski-open subset of $Y$. Put $d=\dim Y$, $n=\dim X-\dim Y$ and $D=K_{X/Y}+\Delta$, with $K_{X/Y}=K_X-f^*K_Y$. Denote the birational variation dimension of $f$ by $\operatorname{Var}(f)$. For a rational Cartier divisor $A$ on a normal projective variety $Z$, denote the Kodaira dimension of $A$ by $\kappa(Z,A)$. Then $\kappa(F,K_F+\Delta_F)=n$ holds on a general fiber $F$ of $f$.

\begin{theorem}\label{thm:relative-sections}
There exist a positive integer $N$ with $ND$ Cartier and a nonzero finite dimensional subspace $V_N\subset H^0(X,\cO_X(ND))$ such that the induced rational map has image dimension $n$ on a general fiber of $f$. 
\end{theorem}

Thus for every $\ell\geq 1$, the subspace $\operatorname{Sym}^\ell V_N\subset H^0(X,\cO_X(\ell ND))$ also induces a rational map that is generically finite on a general fiber of $f$. Multiplying by sections on a line bundle over $Y$ implies one aspect of the following inequality.

\begin{theorem}\label{thm:base-twist}
For every rational Cartier divisor $L$ on $Y$ with $\kappa(Y,L)\geq 0$, one has
\begin{equation}\label{eq:base-twist}
\kappa(X,D+f^*L)\geq n+\max\{\operatorname{Var}(f),\kappa(Y,L)\}.
\end{equation}
\end{theorem}

\begin{corollary}[Iitaka subadditivity]\label{cor:iitaka}
Under the same hypotheses, one has
\begin{equation}\label{eq:iitaka}
\kappa(X,K_X+\Delta)\geq\kappa(X_y,K_{X_y}+\Delta_y)+\max\{\operatorname{Var}(f),\kappa(Y,K_Y)\} .
\end{equation}
Here the right-hand side is $-\infty$ if $\kappa(Y,K_Y)=-\infty$.
\end{corollary}

Corollary~\ref{cor:iitaka} follows by taking $L=K_Y$ when $\kappa(Y,K_Y)\geq0$. All three results can be generalized to the case of normal varieties (see Corollary~\ref{cor:normal-klt}).

For $\Delta=0$, Koll\'ar proved subadditivity when the general fiber is of general type \cite[p.~363]{Kol87}. Kov\'acs and Patakfalvi proved \eqref{eq:iitaka} for a log canonical fiber space with klt general fibers \cite[Theorem~9.5]{KP}. If $Y$ is smooth and $(X,\Delta)$ is SNC, they also proved the inequality with a rational twist on $Y$ as in \eqref{eq:base-twist} \cite[Theorem~9.9]{KP}. The proof here achieves the needed positivity in an analytic way through the fixed-point metrics of \cite{FX}.

The main idea of the proof is to construct a birational classifying family for log pairs. For a sufficiently divisible integer $m$, we parametrize the fibers by their log-pluricanonical images $W_y$ together with rational line bundle homomorphisms $e_y:\cO_{W_y}(1)\dashrightarrow K_{W_y^{\rm sm}}^{\otimes m}$ encoding the boundary. By Rosenlicht's theorem, we obtain a birational classifying family $p:\mathcal X^\circ_{B_m}\to B_m$ and a dominant rational map $\beta_m:X\dashrightarrow\mathcal X^\circ_{B_m}$ which is generically finite on a general fiber of $f$. Roughly speaking, two fibers $X_y$ and $X_{y'}$ correspond to the same classifying fiber $\Qc_{,z}$ if they are birational and dividing
\[
H^0(X_y,m(K_{X_y}+\Delta_y)),\qquad H^0(X_{y'},m(K_{X_{y'}}+\Delta_{y'}))
\]
by their boundaries $m\Delta_y$ and $m\Delta_{y'}$ induces the same space of rational $m$-canonical differentials under the birational correspondence.

We then show that the Fubini--Study type metric on $\cO_X(m(K_{X/Y}+\Delta))$ induced by the fixed-point metric  descends to $\Km$. By the invariance of the projective $m$-Bergman measure along the null directions of the curvature, we show that the descended metric is smooth on a dense Zariski-open subset and has strictly positive curvature at some point. After an appropriate boundary correction, the descended line bundle extends to a big rational line bundle on a smooth projective compactification of $\mathcal X^\circ_{B_m}$, whose sections in sufficiently large degrees induce the desired linear subsystems on $X$.

The paper is organized as follows. In Section~\ref{sec:fixed-point}, we recall the fixed-point metric on relative log-pluricanonical direct images and its induced Fubini--Study type metric. In Section~\ref{sec:measure}, we establish the invariance of the projective $m$-Bergman measure along the null leaves of the determinant curvature. In Section~\ref{sec:classifying}, we construct the birational classifying family for log pairs and study the curvature of the descended metric. In Section~\ref{sec:extension}, we extend the descended line bundle to a big rational line bundle on a smooth projective compactification. Finally, we prove the main theorems in Section~\ref{sec:proofs}.

\section{Relative log-pluricanonical systems and fixed-point metrics}\label{sec:fixed-point}

Write $\Delta=\Delta_{\rm hor}+\Delta_{\rm vert}$, where the horizontal components are those dominating $Y$.  Put $D_h=K_{X/Y}+\Delta_{\rm hor}$. If $q\Delta$ is Cartier, multiplication by the canonical section of $\cO_X(q\Delta_{\rm vert})$ with zero divisor $q\Delta_{\rm vert}$ induces an isomorphism from $\cO_X(qD_h)$ to $\cO_X(qD)$ over $X\setminus \operatorname{Supp}\Delta_{\rm vert}$. We work with $D_h$ until Section~\ref{sec:proofs}.

\begin{lemma}\label{lem:birational-degree}
Suppose $n>0$ and $d>0$. There are a dense Zariski-open subset $U\subset Y$ and an integer $\ell>0$ such that $\ell \Delta$ is Cartier and, for every $k\geq1$ and $y\in U$, the rational map induced from $k\ell(K_{X_y}+\Delta_y)$ is birational onto its image.
\end{lemma}

\begin{proof}
Take $U_0\subset Y\setminus f(\operatorname{Supp} \Delta_{\rm vert})$ over which $f$ is smooth, such that $(X_y,\Delta_{X_y})$ is klt and $K_{X_y}+\Delta_{X_y}$ is big for every $y\in U_0$. Choose a relatively very ample divisor $A$ on $X$ and an integer $q>0$ with $q\Delta$ Cartier. For each $j\in q\mathbb{Z}_{>0}$, by the proper semicontinuity theorem one knows that 
\[
Z_j=\{y\in U_0,h^0(X_y,\cO_{X_y}(jD_{h,y}-A_y))>0\}
\]
is Zariski-closed in $U_0$. Since $D_{h,y}$ is big for every $y\in U_0$, we have $\cup_{j\in q\mathbb Z_{>0}} Z_j= U_0$. Thus, by the Baire category theorem, we have $Z_\ell =U_0$ for some $\ell \in q\mathbb Z_{>0}$.

By the proper semicontinuity theorem again, after shrinking $U_0$ to a dense Zariski-open subset $U$, we may assume that
\[
h^0(X_y,\cO_{X_y}(\ell D_{h,y}-A_y))
\]
is a positive constant on $U$. By Grauert's proper base change theorem \cite[\S7, Satz~5]{Grau}, $f_*\cO_{X_U}(\ell D_h-A)$ is locally free with stalks $H^0(X_y,\cO_{X_y}(\ell D_{h,y}-A_y))$. After further shrinking $U$, we may assume that this bundle is trivial and $U$ is affine. Choosing an element of a frame, we obtain a section
\[
s\in H^0(U,f_*\cO_{X_U}(\ell D_h-A))= H^0(X_U,\cO_{X_U}(\ell D_h-A)).
\]
Thus the restriction of $s$ to every fiber $X_y$ is nonzero and $B=\operatorname{div}(s)$ is an effective Cartier divisor with $\ell D_h|_{X_U}\sim A+B$. Consequently, since $A$ is relatively very ample, the rational map induced from $k\ell(K_{X_y}+\Delta_y)$ is birational onto its image for every $k\geq1$ and $y\in U$.
\end{proof}

Fix a multiple $m\geq2$ of $\ell$ and write $\alpha=(m-1)/m$. As in the above proof, we assume that $f$ is smooth over $U$, and that $(X_y,\Delta_{X_y})$ is klt and $K_{X_y}+\Delta_{X_y}$ is big for every $y\in U$.  Up to shrinking $U$ further, we may assume that the  direct image $E=f_*\R$ is a trivial vector bundle of positive rank $r$ with proper base change over the Zariski-open subset $U\subset Y$. In particular, $E_y=H^0(X_y,m(K_{X_y}+\Delta_y))$ for every $y\in U$.

Write $\mathfrak b \R=\operatorname{Im}(f^*E\to \R)$ on $X$. Let  $\pi_{\rm pr}:\widetilde X\to X$ be a projective birational morphism which principalizes $\mathfrak b$ and resolves the boundary. As constructed in \cite[\S2.4]{FX},  there is a dense Zariski-open subset  $U^{\mathrm{reg}}\subset U$, called the regularity locus associated to $\pi_{\rm pr}$, which satisfies certain submersion conditions. More specifically, there are local coordinates $(y,w)$ near each point of $\widetilde X_{U^{\rm reg}}$ such that $f\circ \pi_{\rm pr}(y,w)=y$ and, simultaneously, the components of the SNC divisor containing the support of $\pi_{\rm pr}^*\mathfrak b$, the pulled-back boundary and every exceptional divisor are given by equations
\[
w_1=0,\dots,w_k=0.
\]
In particular, $f\circ \pi_{\rm pr}$ is smooth over $U^{\rm reg}$.

We next recall the construction of the fixed-point metric on $E$ in \cite[\S2]{FX}. Over $U^{\rm reg}$, write $\Delta_{\rm hor}=\sum_j\delta_jD_j$ and take a relative top form $\zeta=dw_1\wedge\cdots\wedge dw_n$ in a local submersion coordinate chart. Then we can take a local frame of $\R$, represented as a rational differential, and its associated density on $X_y$ by
\[
e=\zeta^{\otimes m}\prod_j d_j^{-m\delta_j},\qquad
d\mu_{\Delta_y}=\prod_j |d_j|^{-2\delta_j}\,dV_n,
\]
where $d_j$ is the local equation for $D_j$ and $ dV_n=\frac{i^{n^2}}{2^n}\zeta\wedge\bar\zeta$.  Given a local frame $s=(s_1,\ldots,s_r)$ of $E$, write $s_i=f_i e$ with a local coefficients row vector $F=(f_1,\ldots,f_r)$. 

Denote the cone of positive definite Hermitian forms on $E_y$ by $\mathcal P(E_y)$. For a positive definite Hermitian form $A\in \mathcal P(E_y)$ in matrix form relative to the basis $s|_{X_y}$, we define a Fubini--Study type singular Hermitian metric on the rational line bundle $\cO_X(K_{X/Y}+\Delta)|_{X_y}\simeq\cO_{X_y}(K_{X_y}+\Delta_{X_y})$ by
\[
 |\xi|_{\mathrm{FS}(A),x}^2 =\inf\{A(s,s)^{1/m}:s(x)=\xi^{\otimes m }\},\qquad \xi\in \cO_{X_y}(K_{X_y}+\Delta_{X_y})_x.
\]
Here, we use the convention that $\inf\varnothing=\infty$. The local weight of this metric can be computed as
\[
\varphi_A(x)=\frac{2}{m}\sup_{s\in V,\,A(s,s)\leq 1} \{ \log |f_s(x)|,\,\text{locally }\,s=f_se\}=\frac1m\log B_A,\qquad B_A=FA^{-1}F^*.
\]

Now, view $(m-1)\varphi_A$ as the local weights of a singular Hermitian metric on the rational line bundle $L=(m-1)(K_{X_y}+\Delta_{X_y})$ and write $m(K_{X_y}+\Delta_{X_y})$ in the adjoint form $(K_{X_y}+\Delta_{X_y})+L$. Define a new positive definite Hermitian form $T_y(A)\in \mathcal P(E_y)$ as a canonical $L^2$ pairing by
\begin{equation}\label{eq:weight-hilbert-global}
	T_y(A)(u,v):=\int_{X_y} \operatorname{Tr}_{\operatorname{FS}(A)^{m-1}}(\bar{u}\wedge v)=\int_{X_y} c_u^*F^*Fc_v B_A^{-\alpha}\,d\mu_{\Delta_y},
\end{equation}
where locally $u=e Fc_u$ and $v=e Fc_v$ with coefficients column vectors $c_u$ and  $c_v$. The matrix representation of $T_y(A)$ with respect to $s|_{X_y}$ can be written as
\begin{equation}\label{eq:weighted-hilbert}
	T_y(A)= \int_{X_y} F^*F B_A^{-\alpha}\,d\mu_{\Delta_y}.
\end{equation}
Since $ B_A\leq CFF^*$ for some positive constant $C$, each integrand term of \eqref{eq:weighted-hilbert} is controlled by 
\[
(FF^*)^{1/m}d\mu_{\Delta_y},
\] 
which is integrable by the klt condition. On the other hand, for a nonzero $v\in E_y$ with $v=eFc_v$, since $c_v^*F^*Fc_v$ in \eqref{eq:weight-hilbert-global} is positive on an open set, we have $T_y(A)(v,v)\neq 0$ and thus $T_y(A)$ is truly a positive definite Hermitian form on $E_y$. We call $T_y$ the Hilbert--Fubini--Study operator on $\mathcal P(E_y)$.

By \cite[Theorem~2.1]{FX}, the operator $T_y$ is a contraction mapping on $\mathcal P(E_y)$ with respect to the Thompson distance. By the Contraction Mapping Theorem, it has a unique fixed point $G_y$ in $\mathcal P(E_y)$. Therefore, we have fiberwise constructed a Hermitian metric on $E|_\reg$, denoted by $G$. We collect the properties of $G$ from \cite{FX} as follows.

\begin{theorem}[Regularity and semipositive extension]\label{thm:evaluated-extension}
	The fixed-point metric $G$ is smooth and Nakano semipositive on $\reg$. It extends to a semipositive singular Hermitian metric on $E$. The associated Fubini--Study type metric $ h=\operatorname{FS}(G)^{\otimes m} $ on $\R|_{f^{-1}(\reg)}$ is also smooth off the base locus and defines a singular Hermitian metric on the whole $\R $ with positive curvature current. (see \cite[Theorem~2.5, Theorem~3.4, Theorem~5.4]{FX})
\end{theorem}

Here we follow the convention of singular Hermitian metrics on torsion-free coherent sheaves studied in \cite{BP}, \cite{PT}, \cite{HPS}.

Denote by $\Theta^G$ the curvature of $G$ on $\reg$ with respect to the Chern connection, which can be computed as a Hermitian matrix $\Theta^G_{a\bar b}=-\partial_{\bar b}(G^{-1}\partial_a G)$ in a local chart. Write $\tau =i\Tr \Theta^G$, so that $c_1(\det E,\det G)=\tau/(2\pi)$. For any $y\in \reg$ and $\xi\in T_y^{1,0}Y$, define $\tau[\xi]=\tau(\xi,\bar\xi)$. Here, Hermitian forms on $E_y$ are conjugate-linear in the first argument and real $(1,1)$-forms are conjugate-linear in the second argument.

\begin{theorem}[Determinant pinching]\label{thm:determinant-pinching}
There is a positive continuous function $\sigma(y)\in C^0(U^{\mathrm{reg}})$, such that  $0<\sigma(y)\leq\alpha/r$, and at $y\in U^{\rm reg}$ the curvature tensor of the fixed-point metric satisfies the inequalities in the Nakano sense:
\begin{equation}\label{eq:determinant-pinching}
 0\leq \sigma\tau\otimes I\leq i\Theta^G \leq\bigl[r-(r^2-1)\sigma\bigr]\tau\otimes I.
\end{equation}
In particular,
\begin{equation}\label{eq:analytic-kernel} 
\ker \Theta^G_{\xi\bar\xi}\geq\sigma\tau[\xi]I,\qquad \ker i\Theta^G =(\ker\tau)\otimes E_y,\qquad \operatorname{rank}i\Theta^G=r\operatorname{rank}\tau.
\end{equation}
Thus $\tau>0$ is equivalent to strict Nakano positivity of $G$ at $y$.
\end{theorem}

\section{Invariance of the projective $m$-Bergman measure}\label{sec:measure}

\begin{lemma}\label{lem:null-plaques}
On each analytic open subset of $\reg$ where $\tau=i\Tr\Theta^G$ is of constant rank, its kernel induces a foliation with complex leaves. For any simply connected complex submanifold $C$ contained in such a leaf, the restriction $E|_C$ admits a parallel holomorphic $G$-orthonormal frame. 
\end{lemma}

\begin{proof}
Since the real form $\tau$ is closed, for any smooth vector field $A\in  \ker \tau$, we have $\mathcal L_A\tau=d(\iota_A\tau)+\iota_A d\tau=0$ by Cartan's formula. Hence $\iota_{[A,B]}\tau=0$ for any smooth vector fields $A,B\in \ker \tau$. By the Frobenius theorem, there is a unique smooth foliation on the open subset of $\reg $ where $\tau$ is of constant rank.

Since $\tau$ is a real $(1,1)$-form, $\ker \tau$ is invariant under the almost complex structure on $Y$. So the tangent bundle of each leaf of the foliation is invariant under such an almost complex structure, which is well known to be a complex submanifold automatically.

For each tangent vector $\xi\in \ker \tau $, Theorem~\ref{thm:determinant-pinching} shows that  $\Theta^G_{\xi\bar\xi}=0$. Hence by the Cauchy--Schwarz inequality, $\Theta^G_{\xi\bar\eta}=0$ for each pair of tangent vectors $\xi,\eta\in \ker \tau $. So $G$ is flat on $E|_C$. Since the $(0,1)$ part of the Chern connection is $\bar\partial$, any parallel $G$-orthonormal frame of $E|_C$ is holomorphic.
\end{proof}
Choose such a parallel holomorphic $G$-orthonormal frame $\s=(\s_1,\dots,\s_r)$ on $E|_C$. So the matrix of $G$ under this frame is constantly $I_r$. Write $F=(f_1,\ldots,f_r)$ for the coefficients row vector of $\s$ on a chart in $f^{-1}(C)$. Put $B=FF^*$ and define the \textit{$m$-Bergman measure} by
\[
\nu_t=B^{1/m}|_{X_t}\,d\mu_{\Delta_t},
\]
which is in fact globally defined on $X_t$ for each $t\in C$. Noting that 
\[
I_r=T_t(I_r)=\int_{X_t}\frac{F^*F}{B}|_{X_t}\, d\nu_t
\]
for $G_t=I_r$ is the fixed point of $T_t$, we obtain
\begin{equation}\label{eq:pure-m-bergman-measure}
	\nu_t(X_t)=\int_{X_t}d\nu_t=\int_{X_t}\Tr (\frac{F^*F}{B}|_{X_t})\, d\nu_t=\Tr I_r=r.
\end{equation}

For $t\in C$, let 
\begin{equation}\label{eq:rational-map-fiberwise}
	j_t:X_t\dashrightarrow\PP^{r-1},\quad(t,w)\mapsto [f_1(t,w):\dots:f_r(t,w)]
\end{equation}
be the rational map induced by $\sigma|_{X_t}$. So $j_t^*\cO(1)=\cO _{X_t}(m(K_{X_t}+\Delta_t))\simeq \R|_{X_t}$. Let 
\begin{equation}\label{eq:projective-measure}
	\tilde{\nu}_t:=(j_t)_*\nu_t
\end{equation}
be the pushforward measure of $\nu_t$ on $\PP^{r-1}$ of mass $r$ with support $\overline{j_t(X_t\setminus \operatorname{Bs}_{|m(K_{X_t}+\Delta_t)|})}$, called the \textit{projective $m$-Bergman measure}.

\begin{theorem}\label{thm:measure-conservation}
In the above setting, the measures $\tilde\nu_t$ of \eqref{eq:projective-measure} coincide on $\PP^{r-1}$ for all $t\in C$.
\end{theorem}
\begin{proof}
To prove the theorem, we show that for any test function $h\in C^{\infty}(\PP^{r-1},\mathbb R)$, the integral
\begin{equation}
	\int_{\PP^{r-1}}h\,d\tilde{\nu}_t
\end{equation}
is constant in $t$. For this, we construct a perturbed metric of $G$ on $\mathcal E=E\times \mathbb D$ over $\mathcal C=C\times \mathbb D$, so that the integral $\int h\,d\tilde\nu_t$ is the trace of the first derivative of the perturbed metric. Then $\int h\,d\tilde\nu_t$ is constant since $G$ is flat.

We first construct the perturbed metric. Fix $h\in C^\infty(\mathbb P^{r-1},\mathbb R)$ and a disk $\mathbb D$ with coordinate $z$. Let $f_{\mathcal C}:X_C\times\mathbb D\to C\times\mathbb D$ be the trivial extended morphism of $f$. Write $\mathcal C=C\times \mathbb D$, $X_{\mathcal C}=X_C\times \mathbb D$ and $\Delta_{\mathcal C}=\Delta\times \mathbb D$. Consider the  integral line bundle
\[
L=m(K_{X_{\mathcal C}/\mathcal C}+\Delta_{\mathcal C})-K_{X_{\mathcal C}/\mathcal C} =\alpha \mathcal O_{X_{\mathcal C}}(m(K_{X_{\mathcal C}/\mathcal C}+\Delta_{\mathcal C})) +\Delta_{\mathcal C}.
\]
Then $\mathcal E:=f_{\mathcal C*}(m(K_{X_{\mathcal C}/\mathcal C}+\Delta_{\mathcal C}))=f_{\mathcal C*}(K_{X_{\mathcal C}/\mathcal C}+L)$. Define a local weight on $L$ by
\begin{equation}\label{eq:perturbed-weight}
	\psi=\alpha\log B+\sum\delta_j\log|d_j|^2+(z+\bar z)h\circ j_t+c|z|^2.
\end{equation}
Since $(z+\bar z)h\circ j_t+c|z|^2$ is a scalar measurable function on $X_{\mathcal C}$, $\psi$ is a well defined weight on $L$. 

We next prove that $\psi$ defines a singular Hermitian metric $e^{-\psi}$ on $L$ with positive curvature current near $X_C\times \{0\}$ for some $c>0$. Consider 
\[
\mathcal Z= \operatorname{Bs}_{|m(K_{X_{\mathcal C}/\mathcal C}+\Delta_{\mathcal C})|}\cup \operatorname{Supp}\Delta_{\mathcal C}\subset X_{\mathcal C}.
\] 
Then $\psi$ is smooth outside $\mathcal Z$. For any $(x,z)\in X_{\mathcal C}\setminus \mathcal Z$, there is at least one $f_i$ nonvanishing at $(x,z)$, say $f_1\neq 0$. On an affine chart $(1,q_1,\dots,q_{r-1}) $ of $\PP^{r-1}$, define 
\[
\Phi(q,z)=\alpha \log (1+\sum |q_i|^2)+(z+\bar z)h(q)+c|z|^2.
\]
Then $i\partial\bar\partial \psi=(j_t,z)^*i\partial\bar\partial\Phi$ near $(x,z)$, since $f_1$ and $d_j$'s are holomorphic. Now, the complex Hessian of $\Phi$ can be computed as 
\[
\begin{pmatrix}
\alpha g_{\mathrm{FS}}+(z+\bar z)(h_{a\bar b}) & (h_a)\\
(h_{\bar b}) & c
\end{pmatrix},\qquad \text{where }(g_{\mathrm{FS}})_{a\bar b}=\frac{(1+|q|^2)\delta_{ab}-\bar q_aq_b}{(1+|q|^2)^2}.
\]
Suppose that $|\partial h|_{g_{\mathrm{FS}}}$ and $\|h_{a\bar b}\|$ are bounded by $A$. Choose $\delta\le \alpha/(4A)$ and $c>2A^2/\alpha$. Then $\Phi_{a\bar b}$ is semipositive for $|z|<\delta$ by the Schur complement criterion: a Hermitian block matrix $M=( \begin{smallmatrix} A&B\\ B^*&C \end{smallmatrix})$ with $A>0$ is semipositive if and only if $C-B^*A^{-1}B\geq 0$. Thus $\psi$ is a smooth psh function outside $\mathcal Z$ and obviously bounded from above. So $\psi$ extends across $\mathcal Z$ as a psh weight and $e^{-\psi}$ has positive curvature current for $|z|<\delta$. 

Now, consider the canonical $L^2$ pairing  inner product on $H^0(X_t\times \{z\},K_{X_t\times \{z\}}+L|_{X_t\times \{z\}})$ induced from  $(L,e^{-\psi})$. Under the basis $\s|_{X_t\times \{z\}}$, the matrix of such a pairing is
\begin{equation}\label{eq:perturbed-metric-h}
	H_{kl}(t,z)=\int_{X_t}\bar{f}_kf_l B^{-\alpha}e^{-(z+\bar z)h\circ j_t-c|z|^2}d\mu_{\Delta_t}.
\end{equation}
Noting that $e^{-(z+\bar z)h\circ j_t -c|z|^2}$ is uniformly bounded, one knows that $H_{kl}$ is finite and positive definite for $(t,z)\in C\times \{|z|<\delta\}$. Hence by definition of multiplier ideal sheaves, we have
\[
f_{\mathcal C*}((K_{X_{\mathcal C}/\mathcal C}+L)\otimes \mathcal I(e^{-\psi}))= f_{\mathcal C*}(K_{X_{\mathcal C}/\mathcal C}+L)=\mathcal E.
\]
Since $C\subset \reg$, a similar argument for the smoothness of the fixed-point metric in \cite[Theorem~2.5]{FX} shows that $H$ is smooth on $C\times \{|z|<\delta\}$ as well.

By [HPS, Theorem 21.1 and Corollary 21.2], such an $L^2$ pairing defines a semipositive singular Hermitian metric on $\mathcal E$. Since $H$ is smooth, it means that $H$ is semipositive in the Griffiths sense everywhere.

By construction, $H(t,0)=G_t=I_r$ for each $t\in C$. Hence for $\xi \in T^{1,0}_{(t,0)}(C\times \{0\})$, we have $H_\xi(t,0)=H_{\xi\bar\xi}(t,0)=0$. The curvature formula
\[
\Theta^H_{\xi\bar\eta}=H^{-1}H_{\bar\eta}H^{-1}H_\xi-H^{-1}H_{\xi\bar\eta},\qquad \eta \in T_{(t,0)}^{1,0}\mathcal C
\]
shows that $\Theta^H_{\xi\bar\xi}(t,0)=0$ and $\Theta^H_{\xi\bar\eta}(t,0)=-H_{\xi\eta}$. Since $H$ is Griffiths semipositive, $\Theta^H_{\xi\bar\eta}$ is semipositive definite. So by the Cauchy--Schwarz inequality, we have $H_{\xi\bar z}(t,0)=0$ for every $t\in C$. 

Finally, differentiating \eqref{eq:perturbed-metric-h}, we find that
\[
-\operatorname{Tr}H_{\bar z}(t,0)=\Tr\int_{X_t} (h\circ j_t) \bar{f}_kf_l B^{-\alpha}d\mu_{\Delta_t} =\int_{X_t} h\,d\nu_t=\int_{\PP^{r-1}}h\,d\tilde{\nu}_t. 
\]
So $\partial_\xi (\int h d\tilde{\nu}_t)=-\Tr H_{\xi\bar z}(t,0)=0$ in any direction $\xi\in T_t^{1,0}C$. Since $\int h d\tilde{\nu}_t$ is a real function on $C$, its conjugate derivatives vanish too. Therefore, the integral is constant on $C$ and the pushforward measure $\tilde{\nu}_t$ is invariant.
\end{proof}

\section{Birational classifying family for log pairs}\label{sec:classifying}
In this section, we construct the birational classifying family for $f:(X,\Delta)\to Y$. The line bundle descended from $\R$ will be shown to be big in the next section using the curvature positivity of the fixed-point metric. The case $\Delta=0$ has already been considered by Koll\'ar in \cite{Kol87}. Here we use a rational pluricanonical differential to parametrize the variation of the boundary.

\subsection{Birational parametrization of log pairs}\label{sec:marking}

Fix the degree $m$ and the holomorphic frame $s=(s_1,\ldots,s_r)$ of $E$ on $\reg$ chosen in Section~\ref{sec:fixed-point}. 

Let  $V$ be the dual space of $\operatorname{Span}_\C\{s_1,\dots,s_r\}$ and $\PP(V)$ be the projective space of lines in $V$. Then the restriction $s|_{X_y}=(s_1|_{X_y},\dots,s_r|_{X_y})$ induces a rational map $\varphi_y:X_y\dashrightarrow\PP(V)$. By the choice of $m$ and $\reg$, it is birational onto its reduced closed image $W_y=(\overline{\operatorname{Im}\varphi_y})_{\operatorname{red}}$, which is integral and spans $\PP(V)$.

Note that $\tilde s_{i,y}=s_i|_{X_y}/s_{m\Delta_y}$ defines a rational section of $\cO_{X_y}(mK_{X_y})$, called a rational $m$-canonical differential on $X_y$. Since $\varphi_y$ is birational, we can also view $\tilde{s}_{i,y}$'s as rational $m$-canonical differentials on $W_y^{\rm sm}$. Write $x_i\in V^*=H^0(\PP(V),\cO(1))$ for the coordinate section of $\cO(1)$ corresponding to $s_i$. Since $\tilde s_{i,y}/\tilde s_{j,y}=x_i/x_j$ as rational functions on $W_y$, we can define a rational line bundle morphism
\[
e_y:\cO_{W_y}(1)\dashrightarrow K_{W_y^{\rm sm}}^{\otimes m},\qquad e_y(x_i)=\widetilde s_{i,y},
\]
where rational line bundle morphism means a rational section of $K_{W_y^{\rm sm}}^{\otimes m}\otimes\mathcal O_{W_y^{\rm sm}}(-1)$ on $W_y^{\rm sm}$. 

\begin{lemma}\label{lem:marked-graph}
Up to shrinking $\reg$, there is a projective variety $\mathcal P$ such that the pairs $(W_y,e_y)$ are represented by a flat family of integral subvarieties $\Gamma_y\subset \mathcal P$. 
\end{lemma}
\begin{proof}
	Let  $\mathcal{F}(1,n+1;V)$ be the flag variety with tautological bundles $\mathcal L\subset \mathcal P$ of ranks $1$ and $n+1$, respectively. Set
\[
\mathcal T=\mathcal Hom(\mathcal L,\mathcal P/\mathcal L),\qquad
\mathcal J=(\det\mathcal T^*)^{\otimes m}\otimes\mathcal L.
\]
For any $W_y\subset \PP(V)$, consider the Gauss map 
\[
\gamma_y:W_y^{\rm sm}\to \mathcal F(1,n+1;V), \qquad w\mapsto (\ell_w,P_w),
\]
where $\ell_w\subset P_w\subset V$ are the line and $(n+1)$-plane corresponding to $w\in \PP(V)$ and $T_wW_y\subset \PP(V)$. Under the natural isomorphism $T_w\mathbb P(V)\simeq\operatorname{Hom}(\ell_w,V/\ell_w)$, we have
\[
\gamma_y^*\mathcal L=\cO_{W_y^{\rm sm}}(-1),\qquad \gamma_y^* \mathcal T=T_{W_y^{\rm sm}},\qquad \gamma_y^*\mathcal J= K_{W_y^{\rm sm}}^{\otimes m}\otimes\mathcal O_{W_y^{\rm sm}}(-1).
\]

Let $\mathcal P=\mathbb P_{\mathcal{F}}(\mathcal O_{\mathcal F}\oplus\mathcal J)$ be the projective bundle of lines of $\mathcal O_{\mathcal F}\oplus\mathcal J$. Take $\Gamma_y\subset \mathcal P$ to be the reduced closed image of
\[
W_y^{\rm sm}\to \mathcal P,\qquad w\mapsto (\gamma_y(w),[1:e_y(w)]).
\]
One notes that the projection from $\Gamma_y$ to $\mathcal F$ reconstructs $W_y$ followed by the inverse of the Gauss map and the restriction of $\Gamma_y$ to each fiber of $\mathcal P$ reconstructs $e_y$. So the embedding $\Gamma_y\hookrightarrow \mathcal P$ represents the pair $(W_y,e_y)$.

The frame $s$ also induces a rational map $\varphi:X_{\reg}\dasharrow \reg\times \PP(V)$ with scheme-theoretical image $ W$. As explained in the beginning of Section~4.2 in \cite{FX}, up to shrinking $\reg$ further, $ W$ is a flat family commuting with base change, that is, $ W|_{\{y\}\times \PP(V)}=\{y\}\times W_y$. So we can collect $\{\Gamma_y\}_{y\in \reg}$ as a family $\Gamma \subset \reg\times \mathcal P$ commuting with base change. Shrinking $\reg$ further if necessary, one may assume that it is a flat family.
\end{proof}
Given a very ample line bundle on $\mathcal P$, the flat family $\{\Gamma_y\}_{y\in \reg}$ has a constant Hilbert polynomial, say $P$. Then the family determines a morphism
\begin{equation}
	a_m:\reg\to \operatorname{Hilb}^P(\mathcal P),
\end{equation}
where $\operatorname{Hilb}^P(\mathcal P)$ is the corresponding projective Hilbert scheme.

The natural $\operatorname{GL}(V)$ action on $V$ induces an action on $\mathcal P$ and thus on $\operatorname{Hilb}^P(\mathcal P)$. One should note that this action cannot descend to $\operatorname{PGL}(V)$, since $\operatorname{GL}(V)$ acts faithfully on the total space of $\cO_{\PP(V)}(-1)=\PP(V)\sqcup (V\setminus\{0\})$ and thus on $\cO_{\PP(V)}(1)$. For $g\in\mathrm{GL}(V)$, let 
\[
 j_g:g^*\mathcal O_{\PP(V)}(1)\longrightarrow\mathcal O_{\PP(V)}(1)
 \]
be the induced bundle morphism. More explicitly, for $x\in \PP(V)$, write $x=[\ell_x]$ with a line $\ell_x\subset V$. Then $\cO_{\PP(V)}(1)_x=\ell_x^*$, the functionals on $\ell_x$. So for $\lambda\in g^*\cO_{\PP(V)}(1)_x=(g\ell_x)^*$, we have 
\[
j_g(x,\lambda)=(x,(g|_{\ell_x})^*\lambda)=(x,\lambda\circ g).
\]
Consequently, $j_g$ induces a bundle morphism from $g^*\cO_{gW_y}(1)$ to $\cO_{W_y}(1)$ over $W_y$.

Note that $g\Gamma_y=\Gamma_{y'}$ if and only if $gW_y=W_{y'}$ and, on the common smooth domain,
\begin{equation}\label{eq:GL(V)-equivariant-differential}
	(\det (dg)^*)^{\otimes m}\circ g^*e_{y'}=e_y\circ j_g:\quad g^*\cO_{W_{y'}}(1)\dasharrow K_{W_{y}^{\rm sm}}^{\otimes m} .
\end{equation}

\begin{lemma}\label{lem:marked-isometry}
If $g\Gamma_y=\Gamma_{y'}$, then the birational map $\gamma_g=\varphi_{y'}^{-1}\circ g\circ \varphi_y:X_y\dasharrow X_{y'}$ induces an isometry between $E_y$ and $E_{y'}$ with respect to their fixed-point metrics.
\end{lemma}

\begin{proof} We just need to transfer \eqref{eq:GL(V)-equivariant-differential} into corresponding terms on $X_y$ and $X_{y'}$. By definition, write 
\[
\tilde s_{i,y}=s_i|_{X_y}/s_{m\Delta_y},\qquad \tilde s_{i,y'}=s_i|_{X_{y'}}/s_{m\Delta_{y'}}.
\]
Since $\varphi_y^*:H^0(W_y,\cO_{W_y}(1))\simeq E_y=\operatorname{Span}(s_i|_{X_y})$ and $\varphi_{y'}^*:H^0(W_{y'},\cO_{W_{y'}}(1))\simeq E_{y'}=\operatorname{Span}(s_i|_{X_{y'}})$, we have $\gamma_g^*=j_{g}:E_{y'}\to E_y$, where $j_g$ is the line bundle isomorphism $j_g:g^*\cO_{W_{y'}}(1)\to \cO_{W_y}(1)$. Thus \eqref{eq:GL(V)-equivariant-differential} implies 
\begin{equation}\label{eq:GL(V)-equivariance-global-section}
	e_y(\gamma_g^*s_{i,y'})=(d\gamma_g)^*\tilde{s}_{i,y'},
\end{equation}
where $\gamma_g^*$ refers to the pullback through the line bundle morphism and $(d\gamma_g)^*$ refers to the pullback of rational $m$-pluricanonical differentials. Consequently, we have $\operatorname{Span}\{(d\gamma_g)^*\tilde{s}_{i,y'}\}=\operatorname{Span}\{\tilde{s}_{i,y}\}$. So we can write $(d\gamma_g)^*\tilde{s}_{y'}=\tilde{s}_yC$ for some invertible matrix $C$.

Now, express \eqref{eq:weighted-hilbert} in terms of rational differentials. Let $\tilde{F}=(\tilde{f}_1,\dots,\tilde{f}_r)$ be the local coefficients row vector of $\tilde{s}_y$ relative to $\zeta^{\otimes m}$, that is, $\tilde{s}_{i,y}=\tilde{f}_i$. Then we have 
\[
\tilde F=\prod d_j^{-m\delta_j}F,\qquad \tilde{F}_y C=J_{\gamma_g}^m(\tilde F_{y'}\circ\gamma_g)
\]
with Jacobian $J_{\gamma_g}=\det(\partial w'/\partial w)$. For every positive definite Hermitian form $A\in \mathcal P(E_y)$ written in matrix form relative to the basis $s|_{X_y}$, by \eqref{eq:weighted-hilbert} the Hilbert--Fubini--Study operator can be expressed as
\begin{equation}
T_y(A)=\int_{X_y}F^*F B_A^{-\alpha}\,d\mu_{\Delta_y}=\int_{X_y}\tilde F^*\tilde F (\tilde F A^{-1}\tilde F^*)^{-\alpha}\,dV_n .
\end{equation}
Direct computation shows that
\[
\begin{aligned}
T_{y'}(C^*AC)&=\int_{X_{y'}}\tilde F'^*\tilde F' (\tilde F' (C^*AC)^{-1}\tilde F'^*)^{-\alpha}\,dV_n'\\
&=\int_{X_{y}}(\tilde F'\circ \gamma_g)^*(\tilde F\circ \gamma_g)' (\tilde F\circ \gamma_g)' (C^*AC)^{-1}(\tilde F'\circ \gamma_g)^*)^{-\alpha}|J_{\gamma_g}|^2\,dV_n\\
&=\int_{X_y}C^*\tilde F^*\tilde FC (\tilde F A^{-1}\tilde F^*)^{-\alpha}|J_{\gamma_g}|^{-2m+2m\alpha+2}\,dV_n=C^*T_y(A)C.
\end{aligned}
\]
Since $G_y$ is the unique fixed point of $T_y$, we have $T_{y'}(C^*G_yC)=C^*T_y(G_y)C=C^*G_yC$. So $C^*G_yC$ equals the unique fixed point $G_{y'}$ of $T_{y'}$. Therefore $\gamma_g$ induces an isometry between $E_y$ and $E_{y'}$.
\end{proof}
The following result is the reason for considering pairs $(W_y,e_y)$ rather than only birational equivalence, which allow us to preserve strict positivity information to the classifying space without loss of dimension.
\begin{corollary}\label{cor:finite-stabilizers}
The stabilizer of each $\Gamma_y$ in $\operatorname{GL}(V)$ is finite.
\end{corollary}

\begin{proof}
Since the stabilizer $\operatorname{Stab}_{\operatorname{GL}(V)}(\Gamma_y)$ of $\Gamma_y\subset \mathcal P$ is the same as the stabilizer of $[\Gamma_y]\in \operatorname{Hilb}^P\mathcal P$, it is a closed complex algebraic subgroup of $\operatorname{GL}(V)$. On the other hand, it is contained in the unitary subgroup with respect to the dual of the fixed-point metric $G_y^*$ on $E_y^*\simeq V$ by Lemma~\ref{lem:marked-isometry}. 

So for any $A$ in the Lie algebra of $\operatorname{Stab}_{\operatorname{GL}(V)}(\Gamma_y)$, we have $A^*G_y^*+G_y^*A=0$. Since $\operatorname{Stab}_{\operatorname{GL}(V)}(\Gamma_y)$ is complex, we also have $(iA)^*G_y^*+G_y^*(iA)=0$. Together, $A=0$. Hence $\operatorname{Stab}_{\operatorname{GL}(V)}(\Gamma_y)$ must be a finite subgroup.
\end{proof}

\begin{lemma}\label{lem:marked-plaque}
Let $C$ be a simply connected complex submanifold contained in a leaf of $\ker \tau$ as in Theorem~\ref{thm:measure-conservation}. Then $\Gamma_t$'s lie in the same $\operatorname{GL}(V)$-orbit for $t\in C$.
\end{lemma}

\begin{proof}
In the parallel $G$-orthonormal frame $\sigma$, Theorem~\ref{thm:measure-conservation} shows that the projective $m$-Bergman measures $\tilde\nu_t$ are the same measure on $\PP(V)$. Let $W\subset\PP(V)$ be their common support, which is the reduced closed image of the rational maps induced by $\sigma|_{X_t}$ by Lemma~\ref{lem:null-plaques}.

Cover $W^{\rm sm}$ by analytic coordinate balls. On each ball, choose a frame $l$ of $\cO_W(1)$ and a holomorphic volume form $\zeta_W$.  Write $x_i=c_i l$ and $e_t(l)=a_t\zeta_W^{\otimes m}$, where $x_i$ is the  coordinate section of $\cO_{\PP(V)}(1)$ corresponding to $s_i$. Then by definition, we have
\begin{equation}\label{eq:marked-density}
d\tilde\nu_t= |a_t|^{2/m}(\sum_i|c_i|^2)^{1/m}
            \frac{i^{n^2}}{2^n}\zeta_W\wedge\bar\zeta_W .
\end{equation}

For any $t,t'\in C$, since the coordinate sections have no common zero, $d\tilde\nu_t=d\tilde\nu_{t'}$ implies $|a_t/a_{t'}|=1$ almost everywhere, and consequently everywhere by continuity. Thus $a_t/a_{t'}=u$ on the ball with a unit constant $u$ by the maximal modulus principle. As $e_t$ and $e_{t'}$ are globally defined on $W^{\rm sm}$, the constant is the same on each ball. So $e_t=ue_{t'}$. 

Return to the original frame $s$. Write $s=\sigma g_t$ with $g_t\in \operatorname{GL}(V)$. Then $ug_{t'}^{-1}g_t$ maps $\Gamma_{t'}$ to $\Gamma_t$.
\end{proof}

\begin{remark}\label{rmk:orbit-tangent}
	For any $y\in \reg$ and $\xi\in \ker \tau_y$, choose a small disk $C_\xi\subset X$ in the direction of $\xi$. In the Chern-normal frame for $G$ at $y$, one can also construct the metric $H$ in Theorem~\ref{thm:measure-conservation} so that 
\[
-\Tr H_{\bar z}H(t,0)=\int_{\PP^{r-1}}h d\tilde\nu_t\quad\text{and}\quad \partial_\xi (\int_{\PP^{r-1}}h d\tilde\nu_t)=0
\]
for every $C^\infty(\PP^{r-1},\mathbb R)$. But both  identities hold only at $t=y$. Nevertheless, from this, similar arguments in the previous Lemma~\ref{lem:marked-plaque} and \cite[Theorem~4.5]{FX} show that $(da_{m})_y(\ker \tau_y)$ lies in the tangent space of the $\operatorname{GL}(V)$-orbit of $[\Gamma_y]$, that is,
\begin{equation}
	(da_{m})_y(\ker \tau_y)\subset T_{[\Gamma_y]}\bigl(\operatorname{GL}(V)\cdot [\Gamma_y]\bigr)\subset T_{[\Gamma_y]}\operatorname{Hilb}^P(\mathcal P).
\end{equation}

\end{remark}

\subsection{The birational classifying quotient and the descended metric}\label{sec:pointed}
In this subsection, we construct the birational classifying family $\mathcal X^\circ_{B_m}\to B_m$ for log pairs. For this, we need the Rosenlicht quotient \cite[Theorem~2]{Ros}: If a complex algebraic group acts on an integral variety $S$, there is an invariant dense Zariski-open subset $S^0$ and a dominant morphism $q:S^0\to B$ such that the fibers of $q$ are exactly the group orbits and the function field $\C(B)$ is the invariant subfield of $\mathbb C(S)$. The quotient is unique up to birational equivalence. In particular, $\dim B$ equals $\dim S$ minus the dimension of a general orbit.

\begin{proposition}[The classifying space]\label{prop:marked-classifier}
There is a dominant rational map $b_m:Y\dashrightarrow B_m$ to a smooth variety $B_m$ such that $b_m$ is smooth on a dense Zariski-open subset $U^\circ\subset Y$ and, for $y,y'\in U^\circ$, $b_m(y)=b_m(y')$  if and only if $\Gamma_y$ and $\Gamma_{y'}$ are $\operatorname{GL(V)}$-equivalent.  
\end{proposition}

\begin{proof}
Let $S=\overline{\operatorname{GL}(V)\cdot a_m(\reg)}$ with its reduced structure in $\operatorname{Hilb}^P\mathcal P$ which is $\operatorname{GL(V)}$-invariant. Applying Rosenlicht's theorem to $S$, we obtain a quotient $q:S^0\to B_M^0$ on a dense Zariski-open subset $S^0\subset S$. Note that $S^0\cap \bigl(\operatorname{GL(V)}\cdot a_m(\reg)\bigr)\neq \varnothing$. Otherwise the $\operatorname{GL(V)}$-invariant closed subset $S\setminus S^0$ would contain $ \operatorname{GL(V)}\cdot a_m(\reg)$ and thus contain $\overline{\operatorname{GL(V)}\cdot a_m(\reg)}=S$. Thus $a_m^{-1}(S^0)$ is a dense Zariski-open subset of $\reg$.

Define $B_m= (B_m^0)^{\rm sm}$ and $b_m=q\circ a_m:Y\dasharrow B_m$. Every point of $S^0$ lies in the orbit of $a_m(y)$ for some $y\in a_m^{-1}(S^0)$, so $b_m$ is dominant. Take $U^\circ\subset a_m^{-1}(S^0)\subset \reg$ to be the smooth locus of $b_m$. Then, by a property of the Rosenlicht quotient, for $y,y'\in U^\circ$, $b_m(y)=b_m(y')$  if and only if $\Gamma_y$ and $\Gamma_{y'}$ are $\operatorname{GL(V)}$-equivalent.
\end{proof}

On any analytic open subset on which $\tau$ has constant rank, Lemma~\ref{lem:marked-plaque} shows that
\begin{equation}\label{eq:ker-tau-ker-bm}
	\ker\tau\subseteq\ker db_m.
\end{equation}
Write $v_m=\dim B_m$. By Corollary~\ref{cor:finite-stabilizers} each orbit in $\operatorname{GL(V)}\cdot a_m(\reg)$ has dimension $\dim \operatorname{GL}(V)$. Hence
\begin{equation}\label{eq:dim-classifying-space}
\dim S=\dim \operatorname{GL}(V) +v_m .	
\end{equation}

\begin{proposition}[The classifying family]\label{prop:pointed-quotient}
Up to shrinking $B_m$, there is a smooth family of relative dimension $n$ and a dominant rational map
\begin{equation}
	p:\Qc\to B_m,\qquad \beta_m:X\dashrightarrow \Qc,
\end{equation}
such that $ p\circ\beta_m=b_m\circ f$ and $\beta_m|_{X_y}$ is generically finite onto its image for general $y\in Y$.

Moreover, there is a dense Zariski-open subset $X^\circ$ on which $\beta_m$ is a holomorphic submersion and $\beta_m|_{X^\circ_y}$ has finite fibers for $y\in U^\circ$. 
\end{proposition}
\begin{proof}
Let $\mathcal G\to S^0$ be the restriction of the universal family over $\operatorname{Hilb}^P(\mathcal P)$ and $\mathcal W\subset S^0\times\PP(V)$ be the associated family of the first component. Then $a_m^*$ pulls $\mathcal W$ to the family $W=\{W_y\}\subset U^\circ \times \PP(V) $. Write $\pi:\mathcal G\to \mathcal W$ and $\tilde a_m:W\to \mathcal W$. Define $D=\mathcal G\cap \bigl(S^0\times(D_0\cup D_\infty)\bigr)$ with $D_0=\PP_{\mathcal F}(\cO_{\mathcal F}\oplus 0)$ and $D_\infty=\PP_{\mathcal F}(0\oplus \mathcal J)$ and let $\mathcal W^0\subset \mathcal W$ be the smooth locus of the projection $\mathcal W\to S^0$. Then 
\[
\mathcal G^0:=\pi^{-1}(\mathcal W^0\setminus \pi(D))\subset \mathcal G
\] 
is a $\operatorname{GL}(V)$-invariant dense Zariski-open subset such that the rational homomorphism $e_z$ is regular and nowhere vanishing on $\pi(\mathcal G^0_z)\subset W_z^{\rm sm}$ for each $z\in S^0$.

Again, applying Rosenlicht's theorem to $\mathcal G^0$, after shrinking it to a $\operatorname{GL}(V)$-invariant dense Zariski-open subset, we obtain a quotient $q_{\mathcal G}:\mathcal G^0\to \Qc$. Since $\mathcal G\to S^0$ is $\operatorname{GL}(V)$-equivariant, up to shrinking $S^0$ if necessary, it descends to a morphism 
\[
p:\Qc\to B_m.
\] 

Now, since $\pi(\mathcal G^0_z)\subset W_z^{\rm sm}$ for every $z\in S^0\subset \operatorname{GL}(V)\cdot a_m(\reg)$, the projection $\pi|_{\mathcal G^0}$ is actually an isomorphism onto its image. Set 
\begin{equation}\label{eq:X-circ}
	X^\circ=X_{U^\circ}\setminus \bigl( \operatorname{Bs}|_{|\R |}\cup \operatorname{Supp}\Delta\cup \varphi^{-1}( W\setminus  W^0) \bigr) ,
\end{equation}
where $\varphi:X_\reg\dasharrow \reg\times \PP(V)$ is the rational map induced from the frame $s$. Since the avoided divisors $D_0$ and $D_\infty$ correspond to $\operatorname{Bs}|_{|\R |}$ and $\operatorname{Supp}\Delta$, respectively, the rational map $\varphi$ is regular on $X^\circ $ with image  $\tilde a_m^{-1}(\pi(\mathcal G^0))$. Define the rational map $\beta_m: X\dasharrow \Qc$ by 
\[
\beta_m=q_{\mathcal G}\circ \pi^{-1}\circ \tilde a_m\circ \varphi: X^\circ \to \Qc.
\]

By finiteness of the stabilizer of Corollary~\ref{cor:finite-stabilizers}, the restriction $q_{\mathcal G}|_{\mathcal G^0_z}$ and thus $\beta_m|_{X^\circ_y}$ have finite fibers. So $\beta_m|_{X_y}$ is generically finite onto its image for $y\in U^\circ$. After shrinking $U^\circ$, $X^\circ$, $B_m$ and $\Qc$ further, we may assume that $\Qc$ is smooth, that $p$ is a smooth surjective morphism of relative dimension $n$ and that $\beta_m|_{X^\circ}$ is a holomorphic submersion. 
\end{proof}
Since the stabilizer of each $\Gamma_y$ in $\operatorname{GL}(V)$ is finite by Corollary~\ref{cor:finite-stabilizers}, we have
\begin{equation}\label{eq:dim-classifying-family}
	\dim \Qc=\dim S+n-\dim \operatorname{GL}(V) =n+v_m.
\end{equation}
One should remember that $X^\circ\subset X$ is a dense Zariski-open subset whose restriction $X^\circ_y$ is also a dense Zariski-open subset of $X_y$ for $y\in U^\circ$.

Next, we descend the line bundle $\R$ and the fixed-point metric to $\Qc$. By differentiating $p\circ\beta_m=b_m\circ f$, we have $dp\circ d\beta_m=db_m\circ df$, which shows that  $\ker df\subset \beta_m^*(\ker dp)$. So $d\beta_m$ induces 
\[
(\det((d_v\beta_m)^*))^{\otimes m}:\beta_m^*\Km \to K_{X/Y}^{\otimes m}.
\]
Since $\beta_m|_{X^\circ _y}$ is finite for $y\in U^\circ $, $(\det((d_v\beta_m)^*))^{\otimes m}$ is actually an isomorphism between line bundles. Now, by construction of $X^\circ$ in \eqref{eq:X-circ}, the section $s_{m\Delta_{\rm hor}}$ is nowhere zero, and thus we obtain an isomorphism
\begin{equation}\label{eq:intrinsic-comparison}
\lambda:=s_{m\Delta_{\rm hor}}\,(\det((d_v\beta_m)^*))^{\otimes m}:\beta_m^*\Km\xrightarrow{\ \sim\ } \R\qquad \text{on } X^\circ .
\end{equation}

\begin{proposition}[The descended line bundle and metric]\label{prop:intrinsic-metric}
There exists a smooth semipositive Hermitian metric $h^\circ$ on $\Km$ such that the line bundle isomorphism
\[
\lambda:(\beta_m^*\Km,\beta_m^*h^\circ) \xrightarrow{\ \sim\ }(\R,h)
\]
over $X^\circ$ is an isometry, where $h=\operatorname{FS}(G)^{\otimes m}$ is the Fubini--Study type metric on $\R $ induced from the fixed-point metric as in Theorem~\ref{thm:evaluated-extension}.
\end{proposition}
\begin{proof}
For $z\in\Qc$ and $\xi\in(\Km)_z$, choose $x\in X^\circ$ with $\beta_m(x)=z$ and define
\[
|\xi|_{h^\circ}^2:=|\lambda_x(\xi)|_h^2.
\]

We first show that this definition is independent of the choice of $x$. Suppose that $\beta_m(x)=\beta_m(x')=z$, where $x\in X_y$ and $x'\in X_{y'}$. By construction, there exists $g\in\operatorname{GL}(V)$ with the corresponding  birational map $\gamma_g:X_y\dashrightarrow X_{y'}$ defined in Lemma~\ref{lem:marked-isometry} such that $\gamma_g(x)=x'$. Moreover, in a neighborhood of $x$, $\gamma_g$ is biholomorphic and satisfies $\beta_{m,y'}\circ\gamma=\beta_{m,y}$, where $\beta_{m,y}:=\beta_m|_{X_y^\circ}$. Now, since $\gamma_g^*$ is isometric by Lemma~\ref{lem:marked-isometry}, we have
\[
\begin{aligned}
|\lambda_x(\xi)|_h^2
&=\min_{e_y( u)(x)=(\beta_{m,y}^*\xi)_x} G_y(u,u)=\min_{e_{y'} (u')(x')=(\beta_{m,y'}^*\xi)_{x'}} G_y(\gamma_g^*u',\gamma_g^*u')\\
&=\min_{e_{y'} u'(x')=(\beta_{m,y'}^*\xi)_{x'}} G_{y'}(u',u')=|\lambda_{x'}(\xi)|_h^2,
\end{aligned}
\]
where the second identity is from the equivariance relation \eqref{eq:GL(V)-equivariance-global-section}. So $h^\circ$ is well-defined and $\beta_m^*h^\circ=\lambda^*h$.

Since $\beta_m:X^\circ\to\Qc$ is a surjective holomorphic submersion, it admits local holomorphic sections $\sigma$ so that $\beta_m\circ \sigma=\operatorname{id}$. Hence  $h^\circ=\sigma^*(\lambda^*h)$
implies that $h^\circ$ is smooth. Moreover, 
\[
i\Theta_{h^\circ} =\sigma^*(i\Theta_h)\geq 0,
\]
which completes the proof.
\end{proof}

\begin{proposition}\label{prop:strict-quotient}
The curvature $i\Theta_{h^\circ}$ of $(\Km,h^\circ)$ is positive definite on an analytic open subset of $\Qc$. Moreover, for every $y\in U^\circ$, one has
\[
\ker db_{m,y}\subseteq\ker\tau_y.
\]
\end{proposition}

\begin{proof}
By the previous proposition, we have $i\Theta_h=\beta_m^*i\Theta_{h^\circ}$. Fix $x\in X^\circ$ over $y$ and $\tilde\xi\in T_xX$, and put $\xi=df_x(\tilde\xi )$. In a Chern-normal frame of $E$ at $y$ and a local frame of $\R$ at $x$, by the standard curvature formula for the Fubini--Study type metric, we have
\begin{equation}\label{eq:evaluated-curvature}
i\Theta_h[\tilde\xi] =\frac{F\Theta^G_{\xi\bar\xi}F^*}{B} +\frac{B\|\partial_{\tilde\xi}F\|^2-|(\partial_{\tilde\xi} F)  F^*|^2}{B^2}, \qquad B=FF^*.
\end{equation}
By Theorem~\ref{thm:determinant-pinching}, the first summand is bounded below by $\sigma_y\tau[\xi]$ for some $\sigma_y>0$. The second summand is nonnegative by the Cauchy--Schwarz inequality and, for vertical $\tilde\xi$, equals the Fubini--Study norm of $d\varphi_y(\tilde\xi)$. Since $\varphi_y$ is locally biholomorphic on $X_y^\circ$, we have
\[
i\Theta_h[\tilde\xi]\geq\sigma_y\tau[\xi], \qquad i\Theta_h[\tilde\xi]>0 \quad\text{if }0\neq\tilde\xi\in T_xX_y=\ker df_x.
\]

For any $\xi\in\ker db_{m,y}$, choose a lift $\tilde\xi_0 \in T_xX$ of $\xi$. Since $dp\circ d\beta_m=db_m\circ df$, the vector $d\beta_m(\tilde\xi_0)$ is tangent to the fiber of $p$. As $d(\beta_m|_{X^\circ_y})_x:T_xX_y\to T_{\beta_m(x)}(\mathcal X^\circ_{B_m,b_m(x)})$ is an isomorphism, there is a unique $w\in T_xX_y$ such that $d\beta_m(w)=d\beta_m(\tilde\xi_0)$. Put $\tilde\xi=\tilde\xi_0-w$, which is also a lift of $\xi$. We have
\[
0=i\Theta_{h^\circ}[d\beta_m(\tilde\xi)] =i\Theta_h[\tilde\xi]\geq\sigma_y\tau[\xi]\geq0.
\]
Hence $\ker db_{m,y}\subseteq\ker\tau_y$.

Now, for $y$ in an analytic open subset of $U^\circ$ on which $\tau$ has constant rank, \eqref{eq:ker-tau-ker-bm} shows that
\[
\ker db_{m,y}=\ker\tau_y.
\]
For any $x\in X_y^\circ$ and any tangent vector $0\neq \eta\in T_{\beta_m(x)}\Qc$, since $\beta_m$ is a holomorphic submersion on $X^\circ$, we can always choose a lift $\tilde\xi\in T_xX$ of $\eta$. If $dp(\eta)\neq0$, then
\[
db_m(df_x(\tilde\xi))=dp(d\beta_m (\tilde\xi))=dp(\eta)\neq0,
\]
which implies that $df_x(\tilde\xi)\notin \ker d\beta_{m,y}=\ker \tau_y$. So we have
\[
i\Theta_{h^\circ}[\eta]= i\Theta_h[\tilde\xi] \geq\sigma_y\tau[df_x(\tilde\xi)]>0.
\]

If $dp(\eta)=0$, as $d(\beta_m|_{X^\circ_y})_x$ is an isomorphism, we can take a unique lift $\tilde\xi\in T_xX_y$, and hence
\[
i\Theta_{h^\circ}[\eta]=i\Theta_h[\tilde\xi]>0.
\]
Thus $i\Theta_{h^\circ}$ is positive definite at $\beta_m(x)$.
\end{proof}

As explained in Remark~\ref{rmk:orbit-tangent}, the inclusion $\ker \tau_y\subset \ker db_{m,y}$ holds on the whole $U^\circ$, since the quotient $q:S^0\to B_m$ exactly  contracts the tangent spaces of $\operatorname{GL}(V)$-orbits. So we have the following corollary.

\begin{corollary}\label{cor:marked-rank}
On a dense Zariski-open subset $U^\circ\subset Y$, one has
\begin{equation}\label{eq:marked-rank}
\ker\tau_y=\ker db_{m,y},\qquad \operatorname{rank}\tau_y=v_m,\qquad \operatorname{rank}i\Theta^G_y=r v_m.
\end{equation}
\end{corollary}

\section{Bigness of the descended line bundle}\label{sec:extension}

We first prove an extension result for singular Hermitian line bundles. In order to extend the isomorphism \eqref{eq:intrinsic-comparison} to a projective compactification of $\Qc$, we need to somehow reconstruct the boundary $\Delta\subset X$ to attach to  $\Qc$.

Let $(L_M,h_M)$ be a line bundle with a semipositive singular Hermitian metric on a smooth projective variety $M$ and $(L^\circ,h^\circ)$ be a line bundle with a semipositive smooth Hermitian metric on a smooth quasiprojective variety $Q^\circ$. Suppose that there is a dominant rational map and a rational line bundle morphism
\[
\beta_M:M\dashrightarrow Q^\circ,\qquad \lambda_M:\beta_M^*L^\circ\dashrightarrow L_M,
\]
such that $\lambda_M$ is an isometry on a dense Zariski-open subset of $M$. 

We first take the closure of the graph of $\beta_M$ over any projective compactification of $Q^\circ$. By the flattening theorem \cite[Tag 081R]{Stacks} and desingularity resolution, we obtain a flat projective family  $\tilde\rho:Z\to  Q$ that resolves $\beta_M$. Then, let $\nu:M'\to Z$ be the normalization of the total space $Z$ of this flat family and denote the induced morphisms by $\mu:M'\to M$ and $\rho:M'\to Q$. By flatness and finiteness of normalization, $\rho$ is equidimensional. In particular, every $\rho$-vertical prime divisor of $M'$ dominates a prime divisor of $Q$.

\begin{proposition}\label{prop:metric-extension}
If $i\Theta_{h^\circ}>0$ at some point, there exist a big rational Cartier divisor $H$ on $Q$ and an effective rational Cartier divisor $D_{H}$ on $M'$, endowed with a semipositive singular Hermitian metric $h_H$ and the canonical section metric, such that
\[
(\mathcal O_Q(H)|_{Q^\circ },h_H)=(L^\circ,h^\circ),\qquad (\mu^*L_M^{\otimes a},\mu^*h_M^{\otimes a})\simeq(\rho^*\cO_Q(aH)\otimes\cO_{M'}(aD_{H}),\rho^*h_H^{\otimes a}\otimes h_{aD_H})
\]
for every positive integer $a$ with  $aH, aD_H$ Cartier.\end{proposition}

\begin{proof}

Extend $L^\circ$ to a line bundle $\cO_Q(H_0)$ on $Q$ by closing the divisor of a rational section, and view $\lambda_M$ as a rational section of $\mu^*L_M\otimes\rho^*\cO_Q(-H_0)$. Write $D_0=\operatorname{div}(\lambda_M)=\sum_E d_E E$. In local frames $e_0$ of $\cO_Q(H_0)$ and $e_M$ of $\mu^*L_M$, write $\lambda_M(\rho^*e_0)=g e_M$. Denote the corresponding weights of $h^\circ$ and $\mu^*h_M$ by $\phi_0$ and $\phi_M$, respectively. Since $\lambda_M$ is locally an isometry, we have
\begin{equation}\label{eq:extension-weight-comparison}
\phi_M=\rho^*\phi_0+\log|g|^2.
\end{equation}
By uniqueness of psh extension, the identity extends from the isometry locus to the locus where $\rho^*\phi_0$ is smooth and $g$ is a unit on the smooth locus of $M'$. 

At a general point of a $\rho$-horizontal prime divisor $E=(z=0)$, we can write $g=u z^{d_E}$ with a holomorphic unit $u$ and $\rho^*\phi_0$ smooth. Since $\phi_M$ is psh and hence locally bounded above, \eqref{eq:extension-weight-comparison} shows that $d_E\geq0$. For each prime divisor $P\subset Q$, write $\rho^*P=\sum_{E\mapsto P}e_E E$ with $e_E>0$ and set
\begin{equation}\label{eq:boundary-correction}
c_P=\min_{E\mapsto P}\frac{d_E}{e_E},\qquad H=H_0+\sum_P c_P P,\qquad D_{H}=D_0-\sum_P c_P\rho^*P.
\end{equation}
Here the minimum is taken over all components of $\rho^*P$, including those with $d_E=0$. Only finitely many $c_P$ are nonzero. Then $D_{H}$ is rational Cartier and
\[
\operatorname{ord}_E D_{H}=\begin{cases}
d_E\geq0,& E\text{ horizontal},\\
d_E-c_Pe_E\geq0,& E\mapsto P.
\end{cases}
\]
Hence $D_{H}\geq0$. Let $s$ be the canonical rational section of $\cO_Q(a(H-H_0))$. Then $\lambda_M^{\otimes a}/\rho^*s$ is a rational section of $\mu^*L_M^{\otimes a}\otimes\rho^*\cO_Q(-aH)$ with divisor $aD_H$, which induces the desired isomorphism. 

We next show that $h^\circ$ extends to a semipositive singular Hermitian metric $h_H$ on $H$. Let $Q_0\subset Q$ be a common dense Zariski-open subset of $Q$ and $Q^\circ$ avoiding the correction divisors. For a divisorial component $P$ of $Q\setminus Q_0$, take local coordinates $(t,t')$ at a general point of $P$ with $P=(t=0)$. With respect to the local frame $t^{-c_P}e_0$ of $H$, the weight of $h_H$ on $Q_0$ is
\[
\phi_H=\phi_0+c_P\log|t|^2.
\]
Choose a component $E$ of $\rho^*P$ with $d_E=c_Pe_E$. At a general smooth point of $E$ where $E\to P$ is submersive, write $E=(z=0)$, $g=u_1z^{d_E}$ and $t\circ\rho=u_2z^{e_E}$ with holomorphic units $u_1,u_2$. By \eqref{eq:extension-weight-comparison}, on the punctured neighborhood we have
\begin{equation}\label{eq:minimizing-component}
\begin{aligned}
\rho^*\phi_H
&=\phi_M+(c_Pe_E-d_E)\log|z|^2
+c_P\log|u_2|^2-\log|u_1|^2\\
&=\phi_M+c_P\log|u_2|^2-\log|u_1|^2\leq C,
\end{aligned}
\end{equation}
since $\phi_M$ is psh. Replacing $z$ by $zu_2^{1/e_E}$ and completing $(z,\rho^*t')$ to local coordinates $(z,t',w)$ on $M'$, we have $\rho(z,t',w)=(z^{e_E},t')$. In particular, on a transverse slice with $w$ fixed, $\rho$ maps a small polydisk onto a neighborhood of the point of $P$. Thus
\[
\phi_H(t,t')=\rho^*\phi_H(z,t',w)\leq C,
\qquad z^{e_E}=t\neq0.
\]
So $\phi_H$ extends as a psh function across a dense Zariski-open subset of $P$ (the image of the above good locus contains such an open subset).

After treating all divisorial components of $Q\setminus Q_0$, the remaining locus is contained in a closed analytic subset of codimension at least two. By the Hartogs extension theorem for psh functions, the local weights extend uniquely and hence define a singular semipositive metric $h_H$ on $H$.

Finally, for an integer $a>0$ with $aH$ Cartier, put $T=\frac{a}{2\pi}i\Theta_{h_H}\in c_1(\cO_Q(aH))$. Since $h_H$ is smooth with strictly positive curvature on a nonempty analytic open subset $\Omega\subset Q_0$,  Boucksom's volume inequality
\cite[Proposition~3.1]{Bou} shows that 
\begin{equation}\label{eq:target-volume}
\operatorname{vol}(aH)\geq\int_Q(T_{\rm ac})^{\dim Q}
\geq\int_\Omega\left(\frac{a}{2\pi}i\Theta_{h_H}\right)^{\dim Q}>0.
\end{equation}
Thus $H$ is big.
\end{proof}

Now, let  $Q$ be a smooth projective compactification of $\Qc$. Up to flattening and desingularity resolution, we can construct a projective normal modification $\mu:X'\to X$  with a morphism $\rho:X'\to Q$ such that $\rho=\beta_m\circ \mu$ and $\rho$ is equidimensional.

Applying the proposition to the birational classifying family $p:\Qc\to B_m$, we obtain the following result.
\begin{proposition}\label{prop:big-extension}
There exist a big rational Cartier divisor $H$ on $Q$ extending $\Km$ and an effective rational Cartier divisor $D_{H}$ on $X'$ such that for every integer $a>0$ with $aH,aD_H$ integral,
\begin{equation}\label{eq:cleared-comparison}
\mu^*\cO_X(amD_h)\simeq\rho^*\cO_Q(aH)\otimes\cO_{X'}(aD_{H}).
\end{equation}
The isomorphism is compatible with $\lambda^{\otimes a}$ in \eqref{eq:intrinsic-comparison} with multiplication by the canonical section of $aD_{H}$.
\end{proposition}

\begin{proof}
By Theorem~\ref{thm:evaluated-extension}, $h=\operatorname{FS}(G)^{\otimes m}$ is a singular semipositive Hermitian metric on $\R$. By Propositions~\ref{prop:intrinsic-metric} and~\ref{prop:strict-quotient}, the rational isomorphism $\lambda:\beta_m^*\Km\dashrightarrow\R$ is isometric on $X^\circ$ and $i\Theta_{h^\circ}$ is strictly positive on a nonempty analytic open subset of $\Qc$. Take 
\[
(M,L_M,h_M)=(X,\R,h),\qquad(Q^\circ,L^\circ,h^\circ)=(\Qc,\Km,h^\circ).
\] 
Then Proposition~\ref{prop:metric-extension} proves the result.
\end{proof}

\section{Proof of the main theorems}\label{sec:proofs}

\begin{proposition}\label{prop:finite-degree-sections}
Suppose $n>0$ and $d>0$. For the chosen degree $m$, there exist a positive integer $N\in m\mathbb Z$ and a subspace $V_N\subset H^0(X,\cO_X(ND))$ such that the induced rational map has image dimension $n+v_m$ on $X$ and image dimension $n$ on a general fiber. The same holds for the subspace spanned by products of $\ell$ sections of $V_N$ for every $\ell\geq1$.
\end{proposition}

\begin{proof}
Take $Q,X',H,D_{H}$ and $\mu,\rho$ as in Proposition~\ref{prop:big-extension}. Since $H$ is big, choose a positive integer $a$ such that $|aH|$ is integral and induces a rational map $\Phi:Q\dashrightarrow\PP^k$ generically finite onto its image. Put $N=am$. As $\mu_*\cO_{X'}=\cO_X$, by \eqref{eq:cleared-comparison} and the projection formula, we have an injection
\begin{equation}\label{eq:ordinary-injection}
\begin{aligned}
H^0(Q,\cO_Q(aH))&\hookrightarrow H^0(X',\mu^*\cO_X(ND_h))\simeq H^0(X,\cO_X(ND_h)),\\
u&\longmapsto s_{aD_{H}}\rho^*u .
\end{aligned}
\end{equation}
Let $u_0,\dots,u_k$ be a basis of $H^0(Q,\cO_Q(aH))$ and denote their images in \eqref{eq:ordinary-injection} by $s'_0,\dots,s'_k$. Write $s_i=s_{N\Delta_{\rm vert}}s'_i\in H^0(X,\cO_X(ND))$ and put $V_N=\operatorname{Span}_\C\{s_0,\dots,s_k\}$. Then
\[
\mu^*\left(\frac{s_i}{s_0}\right)=\rho^*\left(\frac{u_i}{u_0}\right),\qquad
\frac{s_i}{s_0}=\beta_m^*\left(\frac{u_i}{u_0}\right).
\]
Thus the rational map induced from $V_N$ is $\Phi\circ\beta_m$. Since $\beta_m$ is dominant and $\Phi$ is generically finite onto its image, by \eqref{eq:dim-classifying-family} we have
\[
\dim\operatorname{Im}(\Phi\circ\beta_m)=\dim Q=n+v_m.
\]

Let $Q_0\subset Q$ be the locus where $\Phi$ has finite fibers, which is a dense Zariski-open subset. Since $\beta_m$ is dominant, the inverse image $\beta_m^{-1}(Q_0)$ in $X^\circ$ is also dense and thus intersects every general fiber $X_y$ with a dense Zariski-open subset. By Proposition~\ref{prop:pointed-quotient}, $\beta_m|_{X_y}$ is generically finite onto its image. Consequently, 
\[
\dim\operatorname{Im}((\Phi\circ\beta_m)|_{X_y})=n
\]
for general $y\in Y$. 

Finally, the products of $\ell$ sections of $V_N$ contain $s_i s_0^{\ell-1}$ and $s_0^\ell$, whose ratios contain $s_i/s_0$.  Hence they preserve both image dimensions.
\end{proof}

\begin{proposition}\label{prop:finite-degree-twist}
Suppose $n>0$ and $d>0$. For any rational Cartier divisor $L$ on $Y$ with $\kappa(Y,L)\geq0$, one has
\begin{equation}\label{eq:marked-twist}
\kappa(X,D+f^*L)\geq n+\max\{v_m,\kappa(Y,L)\}\geq n+\max\{\operatorname{Var}(f),\kappa(Y,L)\}.
\end{equation}
\end{proposition}

\begin{proof}
Put $k_L=\kappa(Y,L)$. By Proposition~\ref{prop:finite-degree-sections}, after taking sufficiently divisible  $j\in N\mathbb Z$ with $jL$ integral, we can choose sections $s_0,\dots,s_k\in H^0(X,\cO_X(jD))$ and $b_0,\dots,b_l\in H^0(Y,\cO_Y(jL))$ so that the induced rational maps have image dimensions $n+v_m$ and $k_L$, respectively. In addition, the former map has image dimension $n$ on a general fiber. Consider the subspace of $H^0(X,\cO_X(j(D+f^*L)))$ spanned by $s_i f^*b_a$'s. Its ratios include
\begin{equation}\label{eq:product-ratios}
\frac{s_i f^*b_0}{s_0 f^*b_0}=\frac{s_i}{s_0},\qquad
\frac{s_0 f^*b_a}{s_0 f^*b_0}=f^*\left(\frac{b_a}{b_0}\right).
\end{equation}
In particular, $\kappa(X,D+f^*L)\geq n+v_m$. At a general point $x\in X_y$ with general $y\in Y$, we can choose $n$ of the first ratios and $k_L$ of the base ratios, relabeled as $s_i/s_0$ and $b_a/b_0$, such that
\[
\left.d\frac{s_1}{s_0}\wedge\cdots\wedge d\frac{s_n}{s_0}\right|_{T_xX_y}\neq0,
\qquad
d\frac{b_1}{b_0}\wedge\cdots\wedge d\frac{b_{k_L}}{b_0}\neq0\quad\text{at }y.
\]
Since $f$ is a submersion at a general point $x\in X_y$ for general $y\in Y$, we have
\[
d\frac{s_1}{s_0}\wedge\cdots\wedge d\frac{s_n}{s_0}\wedge
f^*\left(d\frac{b_1}{b_0}\wedge\cdots\wedge d\frac{b_{k_L}}{b_0}\right)\neq0.
\]
Thus $\kappa(X,D+f^*L)\geq n+k_L$, proving the first inequality in \eqref{eq:marked-twist}.

By construction, if $b_m(y)=b_m(y')$, then $W_y$ and $W_{y'}$ are projectively equivalent under the $\operatorname{GL}(V)$-action, and hence $X_y$ and $X_{y'}$ are birationally equivalent. Therefore $\operatorname{Var}(f)\leq\dim B_m=v_m$. This proves \eqref{eq:marked-twist}.
\end{proof}

\begin{lemma}\label{lem:point-cases}
If $n=0$ or $d=0$, the conclusions of Theorems~\ref{thm:relative-sections} and~\ref{thm:base-twist} hold, with $\operatorname{Var}(f)=0$.
\end{lemma}

\begin{proof}
If $n=0$, general fibers are just points by connectedness. So the morphism $f$ is birational. Since $\det df\in\operatorname{Hom}(K_X^{-1},f^*K_Y^{-1})\simeq K_{X/Y}$  defines a nonzero section of $K_{X/Y}$, for any positive integer $N$ with $N\Delta$ Cartier, we have
\[
s_N=(\det df)^{\otimes N}s_{N\Delta}\in H^0(X,\cO_X(ND))\setminus\{0\}.
\]
Thus $V_N:=\C\cdot s_N$ proves Theorem~\ref{thm:relative-sections}. For a sufficiently divisible degree $j$, the image of $H^0(Y,\cO_Y(jL))$ under $b\mapsto s_j f^*b$ gives a subsystem of $j(D+f^*L)$ with image dimension $\kappa(Y,L)$, which proves Theorem~\ref{thm:base-twist} and Corollary~\ref{cor:iitaka}. 

If $d=0$, then $D=K_X+\Delta$ is big by assumption and $f^*L\sim_{\Q}0$, so all of the assertions are automatically true.
\end{proof}

\begin{proof}[Proof of Theorems~\ref{thm:relative-sections} and~\ref{thm:base-twist} and Corollary~\ref{cor:iitaka}]
If $n,d>0$, Theorems~\ref{thm:relative-sections} and~\ref{thm:base-twist} follow from Propositions~\ref{prop:finite-degree-sections} and~\ref{prop:finite-degree-twist}. Otherwise, see Lemma~\ref{lem:point-cases}. When $\kappa(Y,K_Y)\geq0$, taking $L=K_Y$ in \eqref{eq:base-twist} and using $D+f^*K_Y=K_X+\Delta$ implies \eqref{eq:iitaka} if $\kappa(Y,K_Y)\geq0$.
\end{proof}

\begin{corollary}\label{cor:normal-klt}
Let $f:X\to Y$ be an algebraic fiber space from a normal projective variety to a smooth projective variety and let $(X,\Delta)$ be an effective rational klt pair. Suppose $(X_y,\Delta_y)$ is a normal klt pair with $K_{X_y}+\Delta_y$ big for general $y\in Y$. Put $D=(K_X+\Delta)-f^*K_Y$. Then the conclusions of Theorems~\ref{thm:relative-sections} and~\ref{thm:base-twist} and Corollary~\ref{cor:iitaka} hold.
\end{corollary}

\begin{proof}
Take a projective log resolution $\pi:\widehat X\to X$ of $(X,\Delta)$ and write
\begin{equation}\label{eq:discrepancy-transfer}
K_{\widehat X}+\Delta^+=\pi^*(K_X+\Delta)+\Delta^-,\qquad \Delta^+,\Delta^-\geq0,
\end{equation}
where $\Delta^+$ and $\Delta^-$ have no common components. By the klt condition, $\Delta^+$ is an SNC divisor with coefficients less than one and $\Delta^-$ is $\pi$-exceptional. Put $\widehat f=f\circ\pi$ and $\widehat D=K_{\widehat X/Y}+\Delta^+$. Then $\widehat f$ has connected fibers since $\pi_*\cO_{\widehat X}=\cO_X$. Since $X$ is normal, for general $y\in Y$ with $\pi_y$ birational,  the pair $(\widehat X_y,\Delta^+|_{\widehat X_y})$ is still klt and
\[
K_{\widehat X_y}+\Delta^+|_{\widehat X_y}\sim_{\Q}
\pi_y^*(K_{X_y}+\Delta_y)+\Delta^-|_{\widehat X_y}.
\]
Since $\pi_y$ is birational and $\Delta^-|_{\widehat X_y}\geq0$, the right-hand side is big. Thus the  results of the smooth case can apply to $(\widehat X,\Delta^+)\to Y$.

Since $\Delta^-$ is exceptional, $\pi_*\cO_{\widehat X}(j\Delta^-)=\cO_X$, which by the projection formula implies  
\begin{equation}\label{eq:ordinary-transfer}
\begin{aligned}
H^0(X,\cO_X(j(D+f^*L)))&\xrightarrow{\ \sim\ }H^0(\widehat X,\cO_{\widehat X}(j(\widehat D+\widehat f^*L))),\\
u&\longmapsto s_{j\Delta^-}\pi^*u,
\end{aligned}
\end{equation}
for every sufficiently divisible $j>0$. Note that $\operatorname{Var}(\widehat f)=\operatorname{Var}(f)$. Results for $(\widehat X,\Delta^+)\to Y$ transfer to $(X,\Delta)\to Y$ via \eqref{eq:ordinary-transfer}.
\end{proof}

\bibliographystyle{amsalpha}
\bibliography{reference}
\end{document}